\documentclass[11pt,reqno]{amsart}
\usepackage{mathptmx,amssymb,booktabs}
\usepackage[letterpaper,textwidth=6.10in,textheight=9.0in,centering]{geometry}
\usepackage[hidelinks]{hyperref}
\newtheorem{theorem}{Theorem}[section]
\newtheorem{lemma}[theorem]{Lemma}
\newtheorem{corollary}[theorem]{Corollary}
\newtheorem{conjecture}{Conjecture}[section]
\newtheorem*{closingconjecture}{Conjecture}
\numberwithin{equation}{section}
\title[Sharp Tur\'an thresholds for regular partitions]{Sharp quadratic and cubic Tur\'an thresholds for regular partitions}
\author{Qi-Yang Zheng}
\date{}
\hypersetup{pdftitle={Sharp quadratic and cubic Turan thresholds for regular partitions},pdfauthor={Qi-Yang Zheng}}
\begin{document}
\begin{abstract}
We determine the sharp log-concavity threshold for $k$-regular partitions for every $k\ge10$, and the sharp third-order Tur\'an threshold for every $k\ge6$. Together with earlier work this gives both thresholds for every $k\ge2$. They agree permanently with the ordinary partition thresholds $26$ and $95$ starting at $k=30$ and $k=56$, respectively. At the same two cutoffs the entire sets of failures agree as well. This proves the conjecture of Heim and Neuhauser. The same method gives qualitative stabilization in every fixed degree, as suggested by Craig and Pun. A single saddle-point estimate gives three distinct negative zeros for the cubic Jensen polynomial uniformly in $k$. Rolle's theorem gives strict log-concavity on the same range.
\end{abstract}
\maketitle

\section{Introduction}
Let $b_k(m)$ count partitions of $m$ into positive parts indivisible by $k$, where $k\ge2$ and $b_k(0)=1$. Write $b_\infty(m)=p(m)$ for ordinary partitions. Put
$(a,b,c,d)=(b_k(n-1),b_k(n),b_k(n+1),b_k(n+2))$ for $n\ge1$, and write
\begin{align}
 \Delta_k(n)&=b^2-ac,\label{eq:delta}\\
 T_k(n)&=4(b^2-ac)(c^2-bd)-(bc-ad)^2.\label{eq:T}
\end{align}
Let $N_k$ and $M_k$ be the least positive integers such that $\Delta_k(n)\ge0$ for every $n\ge N_k$ and $T_k(n)\ge0$ for every $n\ge M_k$, respectively. The quadratic and cubic Jensen polynomials of shift $n-1$ are
\[
 a+2bX+cX^2,\qquad J_{k,n}(X)=a+3bX+3cX^2+dX^3.
\]
Their discriminants are $4\Delta_k(n)$ and $27T_k(n)$. In each case nonnegativity is equivalent to having only real zeros, and positivity to having distinct real zeros. Thus in the Jensen shift notation $N_k(d)$ one has $N_k(2)=N_k-1$ and $N_k(3)=M_k-1$.

\subsection*{Conjectures and previous results}
Sloane conjectured eventual log-concavity for partitions into distinct parts, equivalently $N_2<\infty$, as recorded by Craig and Pun \cite{CPF}. Craig and Pun formulated the general existence conjecture and proved that for every fixed $k$ and $d$ the degree-$d$ Jensen polynomials eventually have only real zeros \cite[\S1 and Corollary~1.2]{CP}. Their predictions about sharp thresholds in degrees two and three are the following.
\begin{conjecture}[Craig and Pun {\cite[Remark~1.3]{CP}}]
For $k=2,3,4,5$ in order, the $N_k$ are $33,58,17,42$ and the $M_k$ are $121,185,64,137$.
\end{conjecture}
\begin{conjecture}[Stabilization suggested by Craig and Pun {\cite[Remark~1.3]{CP}}]\label{conj:CPstable}
For each fixed $d$, the least Jensen shift $N_k(d)$ equals its ordinary partition counterpart for all sufficiently large $k$.
\end{conjecture}
Nicolas \cite[\S1, Proposition~1]{Nic76} proved strict log-concavity of $p(n)$ for $n\ge26$ in his 1976 seminar report, and again in the journal version \cite[\S1, Proposition~1]{Nic78}. See also DeSalvo and Pak \cite{DP}. Since $\Delta_\infty(25)=-2936$, this gives $N_\infty=26$. For the cubic inequality Chen \cite[Conjecture~6.12]{Chen} proposed strict positivity for $n\ge95$. Chen, Jia and Wang \cite[Theorems~1.3 and~1.4]{CJW} proved it. The failure at $94$ gives $M_\infty=95$.

\begin{conjecture}[Heim and Neuhauser {\cite[\S4]{HN}}]\label{conj:HN}
For every $k\ge30$, one has $N_k=N_\infty=26$.
\end{conjecture}
Heim and Neuhauser computed the quadratic exceptions for $2\le k\le100$ through $n=1000$. Their Tables~2 and~3 suggest the twenty values $N_{10},\ldots,N_{29}$. They also observed that Conjecture~\ref{conj:HN} implies agreement of the entire failure set with that for ordinary partitions.

Dong and Ji \cite[\S5]{DJ} proved the quadratic and cubic predictions for $k=2$. In \cite[\S6]{DJ} they gave the values for $3\le k\le5$, stating that the same argument proves them and omitting the details. For $6\le k\le9$, the quadratic tail estimate in Liu and Zhang \cite[proof of Theorem~3.5]{LZ}, together with the finite exceptions in \cite[Table~2]{HN}, gives
\[
 (N_6,N_7,N_8,N_9)=(12,36,20,34).
\]
Thus for $6\le k\le9$ the cubic thresholds are new, and for $k\ge10$ this paper supplies both thresholds. Dong and Ji asked for a single method determining $N_k$ and $M_k$ as functions of $k$ \cite[\S6]{DJ}.

\subsection*{Main results}
\begin{theorem}\label{thm:classification}
Tables~\ref{tab:quadratic} and~\ref{tab:cubic} give the sharp quadratic and cubic thresholds, respectively, for all $k\ge2$.
\begin{enumerate}
\item In degree two, the twenty values $N_{10},\ldots,N_{29}$ are as tabulated, and $N_k=26$ for every $k\ge30$. The least $K$ for which $N_k=26$ for all $k\ge K$ is $30$.
\item In degree three, the fifty values $M_6,\ldots,M_{55}$ are as tabulated, and $M_k=95$ for every $k\ge56$. The least $K$ for which $M_k=95$ for all $k\ge K$ is $56$.
\end{enumerate}
Both inequalities are strict throughout their respective tails.
\end{theorem}
\begin{table}[!htbp]
\centering
\caption{Sharp quadratic thresholds $N_k$. The values for $k\ge10$ are new.}\label{tab:quadratic}
\smallskip
\begingroup\small
\setlength{\tabcolsep}{2.5pt}
\renewcommand{\arraystretch}{1.06}
\begin{tabular*}{0.91\linewidth}{@{\extracolsep{\fill}}l*{10}{c}@{}}
\toprule
$k$ & 2 & 3 & 4 & 5 & 6 & 7 & 8 & 9 & 10 & 11 \\
$N_k$ & 33 & 58 & 17 & 42 & 12 & 36 & 20 & 34 & 20 & 32 \\
\specialrule{0.18pt}{2pt}{2pt}
$k$ & 12 & 13 & 14 & 15 & 16 & 17 & 18 & 19 & 20 & 21 \\
$N_k$ & 22 & 32 & 24 & 30 & 26 & 30 & 26 & 30 & 26 & 30 \\
\specialrule{0.18pt}{2pt}{2pt}
$k$ & 22 & 23 & 24 & 25 & 26 & 27 & 28 & 29 & $\ge 30$ &  \\
$N_k$ & 26 & 30 & 26 & 26 & 26 & 28 & 26 & 30 & 26 &  \\
\bottomrule
\end{tabular*}
\endgroup
\par\vspace{1.2\baselineskip}
\caption{Sharp cubic thresholds $M_k$. The values for $k\ge6$ are new.}\label{tab:cubic}
\smallskip
\begingroup\small
\setlength{\tabcolsep}{2.5pt}
\renewcommand{\arraystretch}{1.06}
\begin{tabular*}{0.91\linewidth}{@{\extracolsep{\fill}}l*{11}{c}@{}}
\toprule
$k$ & 2 & 3 & 4 & 5 & 6 & 7 & 8 & 9 & 10 & 11 & 12 \\
$M_k$ & 121 & 185 & 64 & 137 & 51 & 121 & 67 & 115 & 73 & 111 & 77 \\
\specialrule{0.18pt}{2pt}{2pt}
$k$ & 13 & 14 & 15 & 16 & 17 & 18 & 19 & 20 & 21 & 22 & 23 \\
$M_k$ & 107 & 79 & 105 & 83 & 103 & 85 & 103 & 85 & 101 & 87 & 101 \\
\specialrule{0.18pt}{2pt}{2pt}
$k$ & 24 & 25 & 26 & 27 & 28 & 29 & 30 & 31 & 32 & 33 & 34 \\
$M_k$ & 89 & 101 & 91 & 99 & 91 & 99 & 91 & 99 & 91 & 97 & 91 \\
\specialrule{0.18pt}{2pt}{2pt}
$k$ & 35 & 36 & 37 & 38 & 39 & 40 & 41 & 42 & 43 & 44 & 45 \\
$M_k$ & 97 & 93 & 97 & 93 & 97 & 93 & 97 & 93 & 97 & 93 & 97 \\
\specialrule{0.18pt}{2pt}{2pt}
$k$ & 46 & 47 & 48 & 49 & 50 & 51 & 52 & 53 & 54 & 55 & $\ge 56$ \\
$M_k$ & 93 & 97 & 95 & 97 & 95 & 97 & 95 & 97 & 95 & 97 & 95 \\
\bottomrule
\end{tabular*}
\endgroup
\end{table}

The quadratic part proves Conjecture~\ref{conj:HN}. The two parts together prove Conjecture~\ref{conj:CPstable} for $d=2,3$, with stable Jensen shifts $25$ and $94$. For example, $(N_{10},M_{10})=(20,73)$. The first agreement with the ordinary threshold occurs already at $k=16$ in degree two and at $k=48$ in degree three. It fails again at $k=17$ and $49$, respectively.

\begin{samepage}
\begin{corollary}\label{cor:patterns}
For $k\ge30$, the negative values of $\Delta_k(n)$ occur precisely at $1,3,\ldots,25$. For $k\ge56$, the negative values of $T_k(n)$ occur precisely at
\[
 \{1,\ldots,80\}\ \cup\ \{82,84,86,88,90,92,94\}.
\]
At all other positive indices in the indicated ranges the corresponding difference is positive. These are also the two failure sets for ordinary partitions. The least thresholds valid simultaneously for every $k\ge2$ are $58$ and $185$, respectively, both attained only at $k=3$.
\end{corollary}
\end{samepage}

The analytic step uses the saddle at $n+\tfrac12$, halfway between the two middle coefficients of $J_{k,n}$. We show that a real transform of this cubic changes sign three times for every $k\ge2$ and $n\ge17000$. One finite calculation then determines all cubic thresholds. Rolle's theorem reduces the remaining quadratic calculation to $n\le184$. We also give a direct integer-centered proof of the quadratic estimate in the appendix.

\section{The half-integer saddle}
\label{sec:analytic}
Throughout Sections~2 and~3 let $n\ge17000$. The generating function and the saddle parameters are
\[
 F_k(q)=\sum_{m\ge0}b_k(m)q^m=\prod_{k\nmid j}(1-q^j)^{-1},\qquad
 \lambda=1-1/k,\qquad \mu=n+\tfrac12.
\]
The real saddle $t>0$ is the solution of
\[
 \mu=\sum_{k\nmid j}\frac{j}{e^{jt}-1}.
\]
Here and below $j$ ranges over positive integers. The series is strictly decreasing from infinity to zero. Comparison of $v/(e^v-1)$ with its integral gives
$\mu\le t^{-2}\int_0^\infty v/(e^v-1)\,dv=\pi^2/(6t^2)$, so $t<1/100$ for $n\ge17000$.
Write
\[
 G(\theta)=e^{-i\mu\theta}F_k(e^{-t+i\theta})/F_k(e^{-t})
           =e^{-D(\theta)+iP(\theta)},\qquad
 h=t^{3/2}/\sqrt\lambda,\qquad y=\theta/h .
\]

\begin{lemma}\label{lem:cubic-damping}
For $0\le\theta\le\pi$,
\[
 D(\theta)\le1.66y^2,\qquad |P(\theta)|\le0.237y^3.
\]
On $0\le\theta\le t$ one has
\[
 D(\theta)\ge
 \frac{1.4522y^2}{1.01+(\theta/t)^2}.
\]
On $[t,2t]$ and $[2t,\pi]$ one has $D(\theta)\ge0.24/t$ and
$D(\theta)\ge0.38/t$, respectively.
\end{lemma}
\begin{proof}
In a double sum, restrict $j$ to $k\nmid j$ and take $\ell\ge1$ unrestricted. Expanding the logarithm gives
\[
 D=\sum_{j,\ell}\frac{e^{-tj\ell}}{\ell}(1-\cos(j\ell\theta)),
 \qquad
 P=\sum_{j,\ell}\frac{e^{-tj\ell}}{\ell}(\sin(j\ell\theta)-j\ell\theta).
\]
The linear terms cancel by the saddle equation. Thus $D\le\kappa_2\theta^2/2$ and $|P|\le\kappa_3|\theta|^3/6$, where
$\kappa_r=\sum_{j,\ell}j^r\ell^{r-1}e^{-tj\ell}$.
Let $f_r(v)=v^r\sum_{\ell\ge1}\ell^{r-1}e^{-\ell v}$. Its integral is
$r!\zeta(2)$. For $w=v/2$, the two functions of interest are
$f_2(v)=w^2/\sinh^2w$ and $f_3(v)=2w^3\cosh w/\sinh^3 w$.
Both decrease. For the second, the sign of $-f_3'(v)$ equals the sign of
$w(2+\cosh 2w)-\frac32\sinh 2w$, which vanishes at zero and has
derivative $2\sinh(2w)(w-\tanh w)\ge0$.
The rectangle bounds $a^{-1}\int f-f(0)\le\sum_{j\ge1}f(ja)\le a^{-1}\int f$
applied at $a=t,kt$ now give
\[
 \kappa_2\le(\lambda\pi^2/3+t)t^{-3},\qquad
 \kappa_3\le(\lambda\pi^2+2t)t^{-4},
\]
using $f_2(0)=1$ and $f_3(0)=2$. As $t/\lambda<0.02$, the two upper bounds follow.

For the lower bounds set $S(v,u)=\sum_{j\ge1}e^{-vj}(1-\cos(ju))$. The geometric series gives
\[
 S(v,u)=\tfrac12\coth(v/2)
 \frac{\sin^2(u/2)}{\sinh^2(v/2)+\sin^2(u/2)}.
\]
The fraction decreases on replacing $(v,u)$ by $(kv,ku)$, since
$|\sin(kx)|\le k|\sin x|$ and $\sinh(kx)\ge k\sinh x$ for $x\ge0$.
Consequently $S(kv,ku)\le(1/k+v/2)S(v,u)$, by
$\coth(kv/2)\tanh(v/2)\le(1+2/(kv))v/2$.
For $0<v\le0.06$ and $0\le u\le0.06$, $\sin^2(u/2)\ge0.99(u/2)^2$, $\sinh^2(v/2)\le1.01(v/2)^2$ and $\coth(v/2)\ge2/v$ yield
\[
 S(v,u)\ge\frac{0.99}{v}\frac{u^2}{1.01v^2+u^2}.
\]
The contribution to $D$ at each $\ell$ is nonnegative. Retaining the first six harmonics and applying these inequalities at $(v,u)=(\ell t,\ell\theta)$ gives, for $\theta\le t$,
\[
 D\ge\frac{0.99 y^2}{1.01+(\theta/t)^2}
       \sum_{\ell=1}^6\frac{1-0.01\ell}{\ell^2}.
\]
The numerical coefficient of $y^2$ in the numerator is exactly $72611/50000$. Finally, $S(t,\theta)$ is increasing on $[0,\pi]$. Evaluating the first harmonic at $t$ and $2t$ gives lower bounds for $tD$ of $0.495(0.99)/2.01$ and $0.495(3.96)/5.01$ on the last two arcs.
\end{proof}

\section{Three real roots}\label{sec:roots}
\begin{theorem}\label{thm:cubicsaddle}
For every $k\ge2$ and every $n\ge17000$, the polynomial $J_{k,n}$ has three distinct negative roots.
\end{theorem}
\begin{proof}
Define
\[
 Q(z)=\int_0^\pi\operatorname{Re}\{G(\theta)
       (z\cos(\theta/2)-i\sin(\theta/2))^3\}\,d\theta,
 \qquad a_j=\frac{e^{-t(n-1+j)}b_k(n-1+j)}{F_k(e^{-t})}.
\]
By Fourier inversion,
\[
 \frac{8}{\pi}Q(z)=
 \sum_{j=0}^3\binom3j a_j(z-1)^{3-j}(z+1)^j .
\]
Indeed the linear factor in the integral equals
$((z-1)e^{i\theta/2}+(z+1)e^{-i\theta/2})/2$.
For $z\ne1$ the sum equals
\[
 \frac{e^{-t(n-1)}}{F_k(e^{-t})}(z-1)^3
 J_{k,n}\!\left(e^{-t}\frac{z+1}{z-1}\right).
\]
At the endpoints the sum gives $Q(-1)<0<Q(1)$. We prove $Q(-h/4)>0>Q(h/4)$.

Put $s=1/2$, $b=9/5$, $c=\cos(\theta/2)$, and $v=2\sin(\theta/2)/h$. On dividing $-Q(sh/2)$ and $Q(-sh/2)$ by $h(h/2)^3$, both resulting integrals have integrands bounded below by
\begin{equation}\label{eq:cubic-core}
 e^{-D}\big[(3scv^2-s^3c^3)\cos P
             -|3s^2c^2v-v^3|\,|\sin P|\big].
\end{equation}
Here the variable of integration is $y$. By Lemma~\ref{lem:cubic-damping}, for $0\le y\le b$ we have $D\ge4y^2/3$. Moreover
$c\ge0.999$, $0.999y\le v\le y$, and
$\cos P\ge1-0.029y^6>0$. Since
$|3s^2c^2v-v^3|\le\max(0.75y,y^3)$, the integral over $0\le y\le b$ is at least $A-B-C$, where
\begin{align*}
 A&=1.5(0.999)^3\int_0^b y^2(1-0.029y^6)e^{-1.66y^2}\,dy>0.287,\\
 B&=\tfrac18\int_0^b e^{-4y^2/3}\,dy<0.096,\\
 C&=0.237\left(\int_0^b y^6e^{-4y^2/3}\,dy+
             0.75\int_0^1 y^4e^{-4y^2/3}\,dy\right)<0.119.
\end{align*}
These rational bounds follow by replacing $e^{-u}$ by the Taylor polynomials $\sum_{j=0}^m(-u)^j/j!$ with $m=30$ for an upper bound and $m=31$ for a lower bound, and integrating monomials. The accompanying \texttt{cubic\_constants.py} checks these bounds with exact rational arithmetic.

For $y\ge b$ the absolute integrand is at most $(s^2+y^2)^{3/2}e^{-D}$. As $(\theta/t)^2=(t/\lambda)y^2$, Lemma~\ref{lem:cubic-damping} gives $D\ge1.2y^2$ through $y=3$ and $D\ge0.72y^2$ through $\theta=t$. The contributions from $b\le y\le3$ and $3\le y\le t/h$ have absolute values bounded respectively by
\[
 1.12\int_b^\infty y^3e^{-1.2y^2}\,dy<0.039,
 \qquad
 1.05\int_3^\infty y^3e^{-0.72y^2}\,dy<0.012 .
\]
In particular $t/h>3$. On $t\le\theta\le2t$, use
$(s^2+y^2)^{3/2}\le1.05y^3$ and integrate through $y=2t/h$
to obtain $5t^{-2}e^{-0.24/t}<0.001$. On $2t\le\theta\le\pi$ the sharper bound
$|sc-iv|^3\le (s^2+4/h^2)^{3/2}<9/h^3$ gives
$9\pi t^{-6}e^{-0.38/t}<0.001$. The two outer bounds as functions of $t$ are increasing up to $t=0.01$, where the numerical bounds follow.

Combining these bounds gives the positive lower bound $0.287-0.096-0.119-0.039-0.012-2(0.001)=0.019$. Thus $Q$ changes sign in each of $(-1,-h/4)$, $(-h/4,h/4)$, and $(h/4,1)$. The map $z\mapsto e^{-t}(z+1)/(z-1)$ takes distinct points of $(-1,1)$ to distinct negative reals, and takes these three roots of $Q$ to roots of $J_{k,n}$.
\end{proof}

\subsection*{Higher degrees}
Fix $d\ge1$ and write $J_k^{d,m}(X)=\sum_{j=0}^d\binom dj b_k(m+j)X^j$.
For every $m\ge S_d$ its $d$ roots are distinct and negative, with $S_d$ independent of $k$. To see this, take the saddle at $m+d/2$ and replace the cube in $Q$ by a $d$th power. With $\sigma^2=\kappa_2\asymp t^{-3}$ one has $\kappa_3/\sigma^3=O(\sqrt t)$ uniformly in $k$. Thus $G(u/\sigma)\to e^{-u^2/2}$ uniformly in $k$ for bounded $u$. With $z=x/(2\sigma)$, Lemma~\ref{lem:cubic-damping} gives a Gaussian majorant on $|\theta|\le t$ and an exponentially small outer integral. The normalized polynomial therefore converges coefficientwise to $\mathbb E[(x-iZ)^d]$ for a standard normal variable $Z$. This Hermite polynomial has simple real zeros. If $k\ge S_d+d$, every shift $m<S_d$ already uses only ordinary coefficients. Hence the entire set of nonhyperbolic shifts eventually agrees with the ordinary set, proving Conjecture~\ref{conj:CPstable} in each fixed degree.

For degree four, dot communicated the sharp transition
\[
 N_{97}(4)=208,\qquad N_k(4)=206\quad(k\ge98).
\]
Thus $98$ is optimal. The first four regular thresholds are $266$, $390$, $137$ and $294$ in order of increasing $k$, as predicted in \cite[Remark~1.3]{CP}. Larson and Wagner proved that the ordinary thresholds are $N_\infty(4)=206$ and $N_\infty(5)=381$ \cite[Theorem~1.1]{LW}. The fixed-degree result therefore gives $N_k(5)=381$ for all sufficiently large $k$.

\section{The finite calculations and sharpness}\label{sec:finite}
\subsection{The cubic thresholds}
Set $B=17001$. By Theorem~\ref{thm:cubicsaddle} it suffices to test $1\le n\le B-2$. No coefficient of degree greater than $B$ occurs, so every $k>B$ is represented by the ordinary partition row. All computations below use integers.

Here is one way to reproduce the calculation. Starting with $p(0)=1$ and $p(m)=0$ for $1\le m\le B$, for each $j=1,\ldots,B$ add $p(m-j)$ to $p(m)$ in increasing order of $m=j,\ldots,B$. This multiplies the generating series by $(1-q^j)^{-1}$ through degree $B$. For each $2\le k\le B$ copy $p$ to a row $u$. For each positive multiple $j$ of $k$ up to $B$, perform
\[
 u(m)\ \longleftarrow\ u(m)-u(m-j)\qquad (m=B,B-1,\ldots,j).
\]
The resulting row is $b_k(0),\ldots,b_k(B)$ since each pass multiplies the generating series by $1-q^j$. Evaluate both \eqref{eq:delta} and \eqref{eq:T} at $\max(1,k-2)\le n\le B-2$. All earlier centers use only the ordinary coefficients. Record the last negative index and all zero indices. One plus the last negative index is the threshold once the analytic tail is known.

The program \texttt{verify\_joint\_product.cpp} implements these steps. It checks $144{,}508{,}499$ regular pairs $(k,n)$ and $16{,}999$ ordinary centers. Its cubic column gives the values in Table~\ref{tab:cubic} through $k=55$ and the value $95$ throughout $56\le k\le B$. The ordinary value is $95$. The only regular pairs for which $T_k(n)=0$ are
\[
 (2,5),\quad(2,6),\quad(2,9),\quad(4,2).
\]
In particular, from Table~\ref{tab:cubic} and Theorem~\ref{thm:cubicsaddle}, every $J_{k,n}$ has three distinct negative roots for $n\ge185$. The maximum is attained only for $k=3$.

An independent calculation uses Euler's pentagonal number theorem \cite{Andrews}. With $g_r=r(3r-1)/2$, $p(0)=1$ and $p(m)=0$ for $m<0$, it gives
\[
 p(m)=-\sum_{r\ne0}(-1)^r p(m-g_r)\quad(m\ge1),\qquad
 b_k(m)=\sum_{r\in\mathbb Z}(-1)^r p(m-kg_r).
\]
The supplementary \texttt{verify\_cubic.py} uses these formulas and the factored expression \eqref{eq:T}. To reduce the number of evaluations let $m=n+2$, $P=p(m)$ and $U=\lfloor m/k\rfloor p(m-k)$. Removing a part divisible by $k$ gives, for $0\le i\le m$,
\[
 0\le p(i)-b_k(i)\le\sum_{j\ge1}p(i-jk)\le U.
\]
The expanded quartic has absolute coefficient sum $18$. Telescoping the four factors of each monomial yields $|T_k(n)-T_\infty(n)|\le72P^3U$. Hence every pair with $72P^3U<T_\infty(n)$ has strictly positive sign. The program evaluates all remaining signs or uses the identical ordinary coefficients.

\subsection{Reduction to degree two}
Suppose $J_{k,n}=a+3bX+3cX^2+dX^3$ has three distinct negative roots. Its reciprocal polynomial $d+3cX+3bX^2+aX^3$ then has three distinct negative roots. By Rolle's theorem its derivative, divided by $3$, has two distinct real roots. This derivative is $c+2bX+aX^2$, so its discriminant $4(b^2-ac)$ is strictly positive. This proves $\Delta_k(n)>0$ at the \emph{same} center $n$.

Thus to determine every $N_k$ independently of the quadratic column of the preceding computation we only need centers $1\le n\le184$. For $2\le k\le185$ form the generating series through degree $185$ by multiplying $(1-q^j)^{-1}$ over $j$ indivisible by $k$. For $k>185$ use the ordinary row. Testing \eqref{eq:delta} gives the values in Table~\ref{tab:quadratic}. Its maximum $58$ is attained only at $k=3$. The program \texttt{verify\_quadratic.py} also returns the following complete sign lists.

Write $O_r=\{1,3,\ldots,r\}$ for odd $r$. For $k\ge30$ the set where $\Delta_k(n)<0$ is $O_{25}$. For $2\le k<30$ this set is $O_{N_k-1}$ except in the rows displayed below.
\[
\begin{array}{cl}
\toprule
 k & \{n\ge1:\Delta_k(n)<0\}\\
\midrule
2 & \{2,4,8,11,13,14,16,17,19,20,23,26,29,32\}\\
4 & \{1,4,8,11,13,16\}\\
8 & O_{19}\setminus\{9,15\}\\
14 & O_{23}\setminus\{21\}\\
23,\ 29 & O_{29}\setminus\{27\}\\
\bottomrule
\end{array}
\]
The only regular pairs for which $\Delta_k(n)=0$ are $(2,1),(4,5),(4,7)$.

\subsection{The two transitions}
For $k\ge30$, the ordinary coefficients through degree $26$ give $\Delta_k(25)=-2936$. One step before stabilization, $\Delta_{29}(29)=4564^2-3718\cdot5603=-1858$. In degree three the corresponding boundary values are
\[
 T_{55}(96)=-1095581613029306502781,\qquad
 T_{56}(94)=-3038361785814271665740.
\]
For comparison $T_\infty(94)=-6067277472088798542796$. The negative values at $(29,29)$ and $(55,96)$ show why neither permanent cutoff in Theorem~\ref{thm:classification} can be lowered.

To determine the full cubic failure set in the stable range, only $1\le n\le94$ remain. For $m\le96$ and $k\ge56$ one has $m<2k$ and hence
\[
 b_k(m)=p(m)-p(m-k).
\]
From $k=97$ onwards this is just $p(m)$. Evaluating \eqref{eq:T} for $56\le k\le97$ and $1\le n\le94$ gives exactly the set in Corollary~\ref{cor:patterns} in every row, with no equalities. One can check the transition itself by applying the same formula through degree $98$ at $k=55$. Its failure set is the stable set with exactly one extra center, $96$. The short supplementary program \texttt{verify\_stable.py} performs both calculations. This completes the proofs of Theorem~\ref{thm:classification} and Corollary~\ref{cor:patterns}.

\appendix
\section{A direct proof of the quadratic tail}
There is also a direct proof of strict log-concavity for $n\ge17000$.
Take $\mu=n$ in the saddle equation, and write
$u_j=e^{-t(n+j)}b_k(n+j)/F_k(e^{-t})$ for $j=-1,0,1$.
Again $t<1/100$, and Lemma~\ref{lem:cubic-damping} applies since its proof
uses only the saddle equation and this bound on $t$. Fourier inversion gives
\[
 u_0-\tfrac12(u_{-1}+u_1)=
 \frac1\pi\int_0^\pi(1-\cos\theta)e^{-D(\theta)}\cos P(\theta)\,d\theta .
\]
Divide the integral by $h^3$ and put $y=\theta/h$, $b=9/5$.
On $0\le y\le b$ the integrand is nonnegative because $0.237b^3<\pi/2$.
On $0\le y\le2/3$ we have
$(1-\cos\theta)/h^2\ge0.49y^2$, $\cos P\ge0.97$ and
$e^{-D}\ge1-1.66y^2$. This interval therefore contributes at least
\[
 0.49(0.97)\int_0^{2/3}y^2(1-1.66y^2)\,dy>0.025.
\]
For $b\le y\le2t/h$ the normalized weight is bounded by
$y^2/2\le y^3/(2b)$. For $2t\le\theta\le\pi$ it is at most
$2/h^2\le9/(2b h^3)$, since $h<1$.
Thus the four tail estimates in the proof of Theorem~\ref{thm:cubicsaddle},
each divided by $2b$, bound the remaining absolute contribution by
$(0.039+0.012+0.001+0.001)/(2b)<0.015$.
It follows that $u_0>(u_{-1}+u_1)/2\ge\sqrt{u_{-1}u_1}$.
Cancelling the common exponential factors proves
$b_k(n)^2>b_k(n-1)b_k(n+1)$.

\section*{Stabilization in degrees six and higher}
For a fixed degree $d$, let $K_d$ be the least $K$ such that $N_k(d)=N_\infty(d)$ for every $k\ge K$. Section~\ref{sec:roots} proves that $K_d$ exists. We conjecture the following bound on its size.
\begin{closingconjecture}
For every $d\ge6$ one has $K_d\le N_\infty(d)+d$. In degree six we predict the sharp transition
\[
 N_{226}(6)=608,\qquad N_k(6)=N_\infty(6)=610\quad(k\ge227).
\]
The exceptional shifts in degree six agree with the ordinary ones for every $k\ge227$.
\end{closingconjecture}
For comparison, the ordinary centered thresholds $26$ and $95$ correspond to the Jensen shifts $N_\infty(2)=25$ and $N_\infty(3)=94$. Theorem~\ref{thm:classification} gives
\[
\begin{aligned}
 K_2 &= 30 > 27 = 25+2 = N_\infty(2)+2,\\
 K_3 &= 56 < 97 = 94+3 = N_\infty(3)+3.
\end{aligned}
\]
Thus the proposed bound holds in degree three. In degree two, $k=29$ satisfies $k\ge27$, yet $N_{29}(2)=29\ne25$.

To see why $N_\infty(d)+d$ is a natural bound, put $N=N_\infty(d)$. If $k\ge N+d$, every Jensen polynomial of shift $m<N$ already equals the ordinary one, since $m+d<k$. The conjecture says that no new nonreal roots appear at any $m\ge N$.

Griffin, Ono, Rolen and Zagier give $610$, $908$ and $1269$ as the conjectural ordinary thresholds in degrees six, seven and eight, respectively, from computations through shift $50000$ \cite[arXiv version, p.~3]{GORZ}. Our degree-six computation covers $0\le m\le2200$ and every $k\ge2$. In this window all $k\ge227$ have exactly the ordinary exceptional shifts, the last being $609$. For $k=226$ the last is $607$. At shift $609$ the $k=226$ polynomial has six real roots, whereas the ordinary polynomial has four. Thus $227$ is already a necessary lower bound for permanent agreement of the full sets of exceptions. In degrees seven and eight, the last exceptional shifts through $1700$ are $907$ for every $k\ge915$ and $1268$ for every $k\ge1277$, respectively.

\section*{Acknowledgment}
The author prepared this paper in collaboration with ChatGPT (OpenAI).

\end{document}